\documentclass[12pt,reqno]{article}

\usepackage[usenames]{color}
\usepackage{xcolor}

\usepackage{amssymb}
\usepackage{amsmath}
\usepackage{amsthm}
\usepackage{amsfonts}
\usepackage{amscd}
\usepackage{graphicx}
\usepackage{enumitem}
\usepackage{comment}

\usepackage[colorlinks=true,
linkcolor=webgreen,
filecolor=webbrown,
citecolor=webgreen]{hyperref}

\definecolor{webgreen}{rgb}{0,.5,0}
\definecolor{webbrown}{rgb}{.6,0,0}

\usepackage{color}
\usepackage{fullpage}
\usepackage{float}

\usepackage{graphics}
\usepackage{latexsym}
\usepackage{epsf}
\usepackage{breakurl}

\makeatletter
\def\@fnsymbol#1{\ensuremath{\ifcase#1\or *\or  \ddagger\or
   \mathsection\or \mathparagraph\or \|\or **\or \dagger\dagger
   \or \ddagger\ddagger \else\@ctrerr\fi}}
\makeatother

\newcommand{\ceil}[1]{\left\lceil #1\right\rceil}

\DeclareMathOperator{\sbfw}{width}
\DeclareMathOperator{\width}{width}
\DeclareMathOperator{\f}{{\bf f}}
\DeclareMathOperator{\mbfl}{ll}

\numberwithin{equation}{section}
\allowdisplaybreaks

\begin{document}

\theoremstyle{plain}
\newtheorem{theorem}{Theorem}
\newtheorem{corollary}[theorem]{Corollary}
\newtheorem{lemma}[theorem]{Lemma}
\newtheorem{proposition}[theorem]{Proposition}

\theoremstyle{definition}
\newtheorem{definition}[theorem]{Definition}
\newtheorem{example}[theorem]{Example}
\newtheorem{conjecture}[theorem]{Conjecture}

\theoremstyle{remark}
\newtheorem{remark}[theorem]{Remark}

\title{Shortest-Border Factorizations of Sturmian Words}

\author{Daniel Gabri\'{c}\footnote{Research supported by NSERC grant RGPIN-2026-04863.}\\
School of Computer Science\\
University of Guelph\\
Guelph, ON N1G 2W1\\
\href{mailto:dgabric@uoguelph.ca}{\tt dgabric@uoguelph.ca}\\
\and
Narad Rampersad\footnote{Research supported by NSERC grant RGPIN-2025-04076.}\\
Department of Math/Stats\\
University of Winnipeg\\
515 Portage Ave.\\
Winnipeg, MB R3B 2E9\\
Canada\\
\href{mailto:n.rampersad@uwinnipeg.ca}{\tt n.rampersad@uwinnipeg.ca}\\
\and 
Jeffrey Shallit\footnote{Research supported by NSERC grant RGPIN-2024-03725.}\\
School of Computer Science\\
University of Waterloo\\
Waterloo, ON  N2L 3G1 \\
Canada\\
\href{mailto:shallit@uwaterloo.ca}{\tt shallit@uwaterloo.ca}}

\maketitle

\begin{abstract}
In the shortest-border factorization of a word, one computes its shortest border, removes it from both ends, and iterates on the result.   We study properties of the shortest-border factorization of prefixes of Sturmian words.  We consider the width of such a factorization (i.e., the number of terms), the length of the longest term, and the length of the shortest term.  We also examine in more detail the shortest-border factorization of prefixes of a specific Sturmian word, namely the famous Fibonacci word ${\bf f} = 01001010 \cdots$.
\end{abstract}

\section{Introduction}

Periods and borders of words have occupied the attention of people studying combinatorics on words for decades; see, e.g.,~\cite{Lyndon&Schutzenberger:1962,Nielsen:1973}.  These concepts also turn out to be quite important for applications such as pattern matching~\cite{Knuth&Morris&Pratt:1977}. 

\subsection{Periods and borders}
A word $w = w[1..n]$ has \emph{period} $p$, for $1 \leq p \leq n$, if $w[i]=w[i+p]$ for $1 \leq i \leq n-p$. We say that $w$ has a \emph{border} of length $m$, for $1\leq m < n$, if $w[1..m]=w[n-m+1..n]$. A word with no border is \emph{unbordered}. For example, {\tt alfalfa} has period $3$ and borders {\tt a} and {\tt alfa}.  Note that we permit borders to overlap; that is, we allow $m \geq n-m+1$. However, it is easy to see that if a word has an overlapping border, then it also has a shorter non-overlapping border. A word has $p<n$ exactly when it has a border of length $n-p$; it is unbordered exactly when its shortest period is $p=n$.

\subsection{Shortest-border factorizations}
The \emph{shortest-border factorization} of a finite word $w$ is defined recursively~\cite{Gabric&Shallit:2023}. An unbordered nonempty word forms a single term. Otherwise, write $w=yw'y$, where $y$ is its shortest border (which, as above, must necessarily be non-overlapping in $w$). The factorization consists of $y$, followed by the factorization of $w'$, followed by $y$. The empty word has no terms. Every term is unbordered. For example, the  factorizations of $0100$ and $01001$ are $(0)(10)(0)$ and $(01)(0)(01)$, respectively.  

The factorization appeared in the 2015 British Olympiad \cite{Olympiad:2015} and was later studied by Goto et al.~\cite{Goto&etal:2018} where it was called the {\it largest block palindrome} of a word.  Palindromic factorizations, studied by Frid, Puzynina, and Zamboni~\cite{Frid&Puzynina&Zamboni:2013}, instead use palindromes as terms.  They made a conjecture concerning the lengths of such factorizations
and periodicity (see also \cite{Saarela:2017}), which was solved recently by Rukavicka~ \cite{Rukavicka:2026},
although there are some small oversights in the published proof.

We study the {\it width\/} $\sbfw(w)$, the number of terms, and the longest term length $\mbfl(w)$. For example, $\sbfw(0100) = 3$ and $\mbfl(0100) = 2$. When $w=\epsilon$, we have $\sbfw(w)=\mbfl(w)=0$. For nonempty unbordered $w$, we have $\sbfw(w)=1$ and $\mbfl(w)=|w|$. 
\begin{lemma}\label{lem:xyx}
    For all finite words $x$ and $y$,
    \[\sbfw(xyx)=2\sbfw(x)+\sbfw(y).\]
\end{lemma}
The proof is given at the start of Appendix~\ref{app:FibFact}. In particular, if $w=yw'y$ where $y$ is the shortest border of $w$, then
\[\sbfw(w) = 2 + \sbfw(w'), \qquad \mbfl(w) = \max(|y|, \mbfl(w')).\]

Related work on bordered and unbordered Sturmian factors includes Saari's study of least periods in the Fibonacci words~\cite{Saari:2007} and its extension to Sturmian words by Currie and Saari~\cite{Currie&Saari:2009}.

\subsection{Main results}
Section~\ref{sec:sturm_width} gives an exact width formula for finite Sturmian words. Section~\ref{sec:prefixes} describes the width of prefixes of infinite Sturmian words, in addition to analyzing the asymptotic averages and fluctuations of these prefix widths. Section~\ref{sturmian-sec} determines the maximum term length attained over shortest-border factorizations of prefixes of characteristic Sturmian words. Finally, Section~\ref{sec:fibonacci} treats the Fibonacci word, describing maximum terms lengths in its factors and shifts, and the average behaviour of its prefix widths. Supporting proofs, figures, and computational verifications are collected in the appendices.

\section{Preliminaries}

For a real number $x$, its \emph{fractional part} is $\{ x \} = x-\lfloor x \rfloor\in [0,1)$. Let $0 < \alpha < 1$ be an irrational real number, and let $0 \leq \beta < 1$
be a real number.  The \emph{Sturmian word} of \emph{slope} $\alpha$ and 
\emph{intercept} $\beta$ is defined to be the infinite binary word
${\bf S}_{\alpha, \beta} = s_{\alpha,\beta}(1) s_{\alpha,\beta}(2) \cdots$
where \[s_{\alpha, \beta} (n) = \lfloor (n+1)\alpha + \beta \rfloor - \lfloor n \alpha + \beta \rfloor.\] In the special case where $\beta = 0$, we get the \emph{characteristic Sturmian
word} ${\bf c}_{\alpha} = c_{\alpha} (1) c_{\alpha} (2) \cdots$. These are
discussed, for example, in \cite[Chap.~9]{Allouche&Shallit:2003}. For more about the theory of Sturmian words, see, for example, \cite{Berstel&Seebold:2002}.  Let $p_{\alpha,\beta}(N)$, or simply $p_N$, be the prefix of ${\bf S}_{\alpha, \beta}$
of length $N \geq 1$.  A finite Sturmian word is a factor of an infinite Sturmian word. All such factors are \emph{balanced}, that is, if $x$ and $y$ are equal-length factors of the same Sturmian word, then $\left||x|_1-|y|_1 \right| \leq 1$, where $|x|_1$ counts the number of $1$'s in $x$.

It is often useful to picture successive letters of a Sturmian word as resulting from successive rotations of the interval $[0,1)$, thought of circularly, by $\alpha$.  Under
this interpretation, the integer boundary at $1$ is passed if and only if the corresponding
bit of ${\bf S}_{\alpha, \beta}$ is $1$. More precisely, the following process outputs the letters $s_{\alpha,\beta}(1) s_{\alpha,\beta}(2) \cdots$. Let $\rho =\{\alpha+\beta\}$. Start with $x=\rho$ and repeatedly add $\alpha$ modulo $1$. At each step, record $1$ if $x+\alpha \geq 1$, and $0$ otherwise. Then replace $x$ by $\{x+\alpha\}$.

Finite words and the Sturmian words defined above are indexed from $1$. The Fibonacci word ${\bf f}$ and general infinite words ${\bf t}$ are indexed from $0$. We say that a word is \emph{nonsingleton} if its length is at least $2$. We will use the following two properties in our main results.

\begin{lemma}
Every nonsingleton unbordered Sturmian word is $0v1$ or $1v0$, where $v$ is a palindrome.
\label{lem4}
\end{lemma}

\begin{proof}

An unbordered factor $u$ of a Sturmian word is either an upper or lower Christoffel word~\cite[Cor.~9.2]{Reutenauer:2015}. By~\cite[Thm.~4.1 and Cor.~4.1]{Berstel&deLuca:1997}, we have either $u \in \{0,1\}$, or $u\in \{0v1,1v0\}$, where $v \in {\rm PER}$, a certain set of periodic finite words. By~\cite[Lemmas 6 and 7]{deLuca&Mignosi:1994}, all elements of ${\rm PER}$ are palindromes.
\end{proof}
Also see \cite{Chuan:1998}.

\begin{lemma}\label{lem:common-orientation}
Suppose $w$ is a finite Sturmian word. Then all nonsingleton terms in the shortest-border factorization of $w$ begin with the same letter and end with the opposite letter.
\end{lemma}

\begin{proof}
Let $w=u_1u_2\cdots u_ku_{k+1}u_k\cdots u_2u_1$ be the shortest-border factorization of $w$ where $u_{k+1}$ is possibly empty. By Lemma~\ref{lem4}, every nonsingleton term is either of the form $0q1$ or $1q0$. By symmetry, it suffices to consider $u_1,\cdots, u_{k+1}$. Suppose, for the sake of a contradiction, that two nonsingleton terms $u_i$ and $u_j$,
with $i<j$, begin with different letters.  Without loss of generality, $u_i=0q1$ and $u_j=1r0$. Consider the factors $X$ and $Y$ where
\[u_1u_2\cdots \overbrace{u_iu_{i+1}\cdots u_j}^{X} \cdots u_ku_{k+1}u_k \cdots \overbrace{u_ju_{j-1}\cdots u_i}^Y \cdots u_2u_1.
\]
We can write $X=0X'0$ and $Y=1Y'1$. Now $X'$ and $Y'$ are factors of the same length with $|X'|_1-|Y'|_1=2$, since $|X|_1=|Y|_1$. This contradicts the balanced property of Sturmian words.
\end{proof}

\section{An exact formula for the width of Sturmian words}\label{sec:sturm_width}

In this section we get an exact formula for the width of the shortest-border
factorization of a finite Sturmian word.

Consider the shortest-border factorization $u_1u_2\cdots u_ku_{k+1}u_k\cdots u_2u_1$ of a finite Sturmian word $w$ of length $N$. The width of $w$ is $2k+\gamma$ where $\gamma=0$ if $u_{k+1}$ is empty, and $\gamma=1$ otherwise. The difference between the length of $w$ and the width of $w$ can be thought of as the loss caused by grouping letters into terms. Each nonempty term $u_i$ contributes $|u_i|-1$ to the loss in width. Consequently,
\[N-\sbfw(w) = 2\sum_{j=1}^{k} (|u_j|-1) + \max(|u_{k+1}|-1,0).\]
Our goal is to derive a formula for this sum in terms of the letters of $w$.

By Lemmas~\ref{lem4} and~\ref{lem:common-orientation}, all terms of $w$ are either single letters, or nonsingleton words all of the form $0v1$ or $1v0$ where $v$ is a palindrome. All but two letters, the $0$ and $1$ at the ends, in the nonsingleton terms are symmetric in that they are contained within the internal palindrome. This suggests the following approach: assign a weight to each letter of the word such that in the sum of the weights, the contribution from the palindromic interiors cancel and the contribution from the endpoints is retained.

Let $\omega: \{1,2,\ldots, N\} \to \mathbb{Z}$ be a function that assigns weights to each index of $w$. To achieve cancellation of the palindromic interiors, we assign additive inverses to positions symmetric about the midpoint, i.e., $\omega(i)= -\omega(N+1-i)$ for all $1\leq i \leq N$. We choose the endpoints to be $\omega(1) = -(N-1)$ and $\omega(N)=N-1$, because in the case that $w$ is unbordered, we lose $N-1$ of the $N$ units of length to obtain the width $1$. For the remaining weights, we choose equally spaced weights so that the middle weight(s) is either $0$ or are $\pm1$. Thus $\omega(i) = 2i-(N+1)$ for all $1\leq i \leq N$. We define \[\Delta(w) = \sum_{i=1}^N \omega(i)w[i],\]
which sums the contributions of the weights of all the $1$'s in $w$. Let $m$ be the number of $1$'s in $w$ and  $\ell_1<\ell_2<\cdots<\ell_m$ be the positions of the $1$'s in $w$. Since the only nonzero terms in the sum occur when $w[i]=1$, we can write
\begin{equation}\label{eq:Delta-definition}
 \Delta(w)=2\sum_{j=1}^{m}\left(\ell_j - \frac{N+1}{2}\right)=2\sum_{j=1}^{m}\ell_j - m(N+1).
\end{equation}
We set $\Delta(\epsilon)=0$. Notice that $\Delta(w)$ measures how far the $1$'s of $w$, collectively, are shifted
from the center of the word.  

Chuan~\cite{Chuan:2004} studies the moment $M_C(w)=\sum_{i=1}^{N}(N+1-i)w[i]$ across conjugacy classes of binary words. Since $\Delta(w)=m(N+1)-2M_C(w)$, our statistic is a centered, rescaled version of this moment. It also satisfies $\Delta(w)=\binom{w}{01}-\binom{w}{10}$, where $\binom{w}{ab}$ counts scattered occurrences of $ab$. Richomme~\cite{Richomme:2026} proved that a balanced word $w$ satisfies $\binom{w}{01}=\binom{w}{10}$ exactly when it is a palindrome. Thus, for finite Sturmian $w$, $\Delta(w)=0$ precisely when $w$ is a palindrome.

\begin{lemma}\label{lem:unbordered-moment}
Let $u$ be a nonempty unbordered Sturmian word.  Then
$
 |\Delta(u)|=|u|-1$.
More precisely, if $|u|>1$, then
\begin{align*}
 u=0q1&\quad\Longrightarrow\quad \Delta(u)=|u|-1,\\
 u=1q0&\quad\Longrightarrow\quad \Delta(u)=-(|u|-1).
\end{align*}
For $|u|=1$, one has $\Delta(u)=0$.
\end{lemma}

\begin{proof}
The case $|u|=1$ is immediate. For $L=|u|>1$, Lemma~\ref{lem4}
gives $u=0q1$ or $u=1q0$, with $q$ a palindrome. The $1$'s in $q$
occur at positions symmetric about the center of $u$, i.e., for every $1$ at position $\ell_j$ in $u$, there is also a $1$ at position $|u|-\ell_j+1$. Therefore, the weights of all the non-central $1$'s in $q$ cancel in pairs; a central $1$, if present, has weight $0$. Thus only the endpoint $1$ contributes to $\Delta(u)$, giving $L-1$
for $0q1$ and $-(L-1)$ for $1q0$.
\end{proof}

We also need a simple identity for symmetric concatenations.

\begin{lemma}\label{lem:symmetric-concatenation}
For arbitrary finite binary words $x$ and $y$, we have
\begin{equation}\label{eq:symmetric-concatenation}
 \Delta(xyx)=2\Delta(x)+\Delta(y).
\end{equation}
\end{lemma}

\begin{proof}
Let $|x|=a$, $|y|=b$, $|x|_1=r$, and $|y|_1=s$.  The two copies of
$x$ occur symmetrically around the center of $xyx$.  Let $P$ and $Q$ be
the respective sums of the positions of the 1's in $x$ and $y$.  Direct
calculation gives
\begin{align*}
 \Delta(xyx)
 &=2\bigl(2P+Q+as+r(a+b)\bigr)
   -(2r+s)(2a+b+1)\\
 &=2\bigl(2P-r(a+1)\bigr)+\bigl(2Q-s(b+1)\bigr)\\
 &=2\Delta(x)+\Delta(y).
\end{align*}
\end{proof}

\begin{theorem}\label{thm:finite-width}
Let $w$ be a finite Sturmian word of length $N$.  Then
$
 \width(w)=N-|\Delta(w)|
$.
\end{theorem}

\begin{proof}
Let $w=u_1u_2\cdots u_ku_{k+1}u_k\cdots u_2u_1$ be the shortest-border factorization of $w$.  Repeatedly applying
Lemma~\ref{lem:symmetric-concatenation} gives
\begin{equation}\label{eq:Delta-factorization}
 \Delta(w)=2\sum_{i=1}^{k}\Delta(u_i)+\Delta(u_{k+1}),
\end{equation}
where $\Delta(u_{k+1})=0$ if $u_{k+1}$ is empty.

By Lemma~\ref{lem:unbordered-moment}, for every nonsingleton term $z$ among
$u_1,\ldots,u_{k+1}$, we have
\begin{equation}\label{eq:term-moment}
 |\Delta(z)|=|z|-1.
\end{equation}
By Lemma~\ref{lem:common-orientation}, all nonzero quantities
$\Delta(u_1),\ldots,\Delta(u_{k+1})$ have the same sign.  Therefore
\eqref{eq:Delta-factorization} and \eqref{eq:term-moment} imply
\begin{equation}\label{eq:absolute-Delta-factorization}
 |\Delta(w)|
 =2\sum_{i=1}^{k}(|u_i|-1)
 +\begin{cases}
   |u_{k+1}|-1,&u_{k+1}\neq\epsilon,\\
   0,& u_{k+1}=\epsilon.
  \end{cases}
\end{equation}
On the other hand,
\[
 N=2\sum_{i=1}^{k}|u_i|+|u_{k+1}|,
\]
while
\[
 \width(w)=2k+
 \begin{cases}
  1,&u_{k+1}\neq\epsilon,\\
  0,&u_{k+1}=\epsilon.
 \end{cases}
\]
Subtracting gives exactly the right-hand side of
\eqref{eq:absolute-Delta-factorization}.  Hence
$N-\width(w)=|\Delta(w)|$.
\end{proof}

\section{Prefixes of infinite Sturmian words}\label{sec:prefixes}
In this section we give an exact formula for the width of prefixes of infinite Sturmian words. We also compute statistics on the asymptotic behaviour of these widths.

Consider a Sturmian word ${\bf S}_{\alpha, \beta}$. Set
$\rho=\{\alpha+\beta\}$. By telescoping, we get
\begin{align}
 |p_{\alpha,\beta}(n)|_1
 &=\sum_{r=1}^{n}s_{\alpha,\beta}(r)\notag\\
 &=\lfloor(n+1)\alpha+\beta\rfloor-\lfloor\alpha+\beta\rfloor\notag\\
 &=\lfloor n\alpha+\rho\rfloor.
 \label{eq:prefix-count}
\end{align}

The position $\ell_j$ of the $j$th 1 in ${\bf S}_{\alpha, \beta}$ is the smallest positive integer $n$ for
which $\lfloor n\alpha+\rho\rfloor=j$.  Equivalently,
$n\alpha+\rho\geq j$.  Thus
\begin{equation}\label{eq:one-position}
 \ell_j=\left\lceil\frac{j-\rho}{\alpha}\right\rceil
\end{equation}
and \eqref{eq:Delta-definition} becomes
\begin{equation}\label{eq:Delta-defintion2}
 \Delta(p_{\alpha,\beta}(N))=2\sum_{j=1}^{m}\left\lceil\frac{j-\rho}{\alpha}\right\rceil - m(N+1).
\end{equation}

\begin{corollary}\label{cor:ceiling-formula}
Let $0<\alpha<1$ be irrational, $0\leq\beta<1$, and $N\geq1$.
We have
\begin{equation}\label{eq:ceiling-formula}
 \width(p_{\alpha,\beta}(N))
 =N-
 \left|2\sum_{j=1}^{m}
 \left\lceil\frac{j-\rho}{\alpha}\right\rceil
 -m(N+1)\right|,
\end{equation}
where $\rho=\{\alpha+\beta\}$ and $m=\lfloor N\alpha+\rho\rfloor$.
\end{corollary}

\begin{proof}
The prefix $p_{\alpha,\beta}(N)$ is a finite Sturmian word.
We have $m=|p_{\alpha,\beta}(N)|_1$.
Apply Theorem~\ref{thm:finite-width}.
\end{proof}

There is an equivalent version involving only floor sums.

\begin{corollary}\label{cor:floor-formula}
Under the same hypotheses,
\begin{equation}\label{eq:floor-formula}
 \width(p_{\alpha,\beta}(N))
 =N-
 \left|m(N+1)-2\sum_{n=1}^{N}\lfloor n\alpha+\rho\rfloor\right|,
\end{equation}
where $\rho=\{\alpha+\beta\}$ and $m=\lfloor N\alpha+\rho\rfloor$.
\end{corollary}

\begin{proof}
Each $1$ at position $\ell_j$ is counted in exactly $N-\ell_j+1$ of the first $N$ prefixes. By \eqref{eq:prefix-count},
\[\sum_{n=1}^N \lfloor n\alpha +\rho\rfloor = \sum_{j=1}^m (N-\ell_j+1) = m(N+1)-\sum_{j=1}^m \ell_j.\]
Substitution in \eqref{eq:Delta-definition} gives
\[
\Delta(p_{\alpha,\beta}(N)) = m(N+1)-2\sum_{n=1}^{N}\lfloor n\alpha+\rho\rfloor.
\]
The result follows from Theorem~\ref{thm:finite-width}.
\end{proof}

\subsection{Average width of shortest-border factorizations of prefixes of Sturmian words}

Next we consider the average normalized width of prefixes of Sturmian words.
For an infinite word ${\bf t}$, define
\begin{equation}\label{eq:avg_width}
A({\bf t}, n)= \frac{1}{n}\sum\limits_{i=1}^n \frac{\sbfw({\bf t}[0..i-1])}{i},
\end{equation}
 the \emph{Ces\`aro mean} of the normalized prefix widths of ${\bf t}$. Dividing each width by the corresponding prefix length allows us to compare the widths of prefixes of different lengths. The quantity $A({\bf t}, n)$ then averages these quotients over the first $n$ nonempty prefixes. The next theorem describes the fluctuations of the normalized widths and their limiting Ces\`aro mean.

\begin{theorem}\label{thm:master-asymptotic}
Let $0<\alpha<1$ be irrational, $0\leq\beta<1$, and $\rho=\{\alpha+\beta\}$.
We have, as $N\to \infty$, 
\begin{align}
 \frac{\width(p_{\alpha,\beta}(N))}{N}
 &=1-|1-\rho-\{N\alpha+\rho\}|+o(1),\label{eq:width-asymptotic}\\
 \lim_{N\to\infty}A({\bf S}_{\alpha,\beta},N)
 &=\frac12+\rho(1-\rho).\label{eq:A-result}
\end{align}
\end{theorem}

\begin{proof}
Let $\delta(N) = \Delta(p_{\alpha,\beta}(N))$. Using the fact that $\lfloor x\rfloor = x-\{x\}$ to expand the floors in~(\ref{eq:floor-formula}), and the fact that $m=\lfloor N\alpha + \rho\rfloor$, we get

\begin{align*}
    \frac{\delta(N)}{N} &= \left(N\alpha + \rho -\{N\alpha+\rho\}\right)\left(1+\frac{1}{N}\right) - \frac{2}{N}\sum_{n=1}^N\left(n\alpha + \rho - \{n\alpha+\rho\}\right) \\
    &= \frac{2}{N}\sum_{n=1}^N\{n\alpha+\rho\}+\left(N\alpha + \rho\right)\left(1+\frac{1}{N}\right) - \frac{2}{N}\sum_{n=1}^N\left(n\alpha + \rho\right) - \left(1+\frac{1}{N}\right)\{N\alpha+\rho\}  \\
    &= \frac{2}{N}\sum_{n=1}^N\{n\alpha+\rho\}-\left(1-\frac{1}{N}\right)\rho  - \left(1+\frac{1}{N}\right)\{N\alpha+\rho\}.
\end{align*}
Since $\alpha$ is irrational, the sequence $(\{n\alpha+\rho\})_{n\geq 1}$ is uniformly distributed modulo $1$,
and hence
\[
\frac2N\sum_{n=1}^{N}\{n\alpha+\rho\} \longrightarrow 2\int_0^1 x\,dx = 1.
\]
(See, for example,~\cite[Theorem~1.2]{Bugeaud:2012}.) 
By the Lipschitz property for absolute value, the property that $||x|-|y|| \leq |x-y|$ for real numbers $x$ and $y$, replacing $\delta(N)/N$ by $1-\rho-\{N\alpha+\rho\}$ inside the absolute value changes the expression by $o(1)$. Hence $\frac{|\delta(N)|}{N} = |1-\rho-\{N\alpha+\rho\}|+o(1)$,
which proves~(\ref{eq:width-asymptotic}).

For~(\ref{eq:A-result}), uniform distribution of
$(\{n\alpha+\rho\})_{n \geq 1}$ modulo $1$ gives
\begin{align*}
 \lim_{N\to\infty}A({\bf S}_{\alpha,\beta},N)
 &=1-\int_0^1 |1-\rho-x|\,dx\\
 &=1-\frac{(1-\rho)^2+\rho^2}{2}
 =\frac12+\rho(1-\rho).
\end{align*}
\end{proof}

A \emph{limit point} of a sequence $(a_N)_{N\geq 0}$ is a real number $\ell$ such that $a_{N_j} \to \ell$ for some positive integers $N_1 < N_2 < \cdots$.

\begin{corollary}\label{thm:cluster-set}
Under the hypotheses of Theorem~\ref{thm:master-asymptotic}, the set of limit points of $\width(p_{\alpha,\beta}(N))/N$ is
$
[\min(\rho,1-\rho),1]
$.
In particular, the limit inferior is $\min(\rho,1-\rho)$ and the limit superior is $1$.
\end{corollary}
\begin{proof}
By \eqref{eq:width-asymptotic}, the normalized widths equal $h(\{N\alpha+\rho\})+o(1)$, where $h(x)=1-|1-\rho-x|$. Uniform distribution of the fractional parts and continuity of $h$ show that their limit-point set is $h([0,1])=[\min(\rho,1-\rho),1]$.
\end{proof}

\section{Maximum term length for characteristic Sturmian words}
\label{sturmian-sec}
In this section we give a simple formula for the maximum length of a term in the shortest-border factorization of a characteristic Sturmian word. Let $p_j = p_{\alpha,0}(j)$ with $p_0=\epsilon$, and $L_{\alpha}(N) =  \mbfl(p_N)$.

\begin{theorem}\label{thm:sturmian_mbfl}
    For every irrational $0<\alpha < 1$,
    \[\max_{N\geq 1} L_\alpha(N) = \left\lceil\frac{1}{\min(\alpha, 1-\alpha)}\right\rceil.\]
\end{theorem}
\begin{proof}
    Suppose $\alpha < 1/2$ and let $T=\lceil 1/\alpha\rceil$. We carry out the shortest-border factorization of $p_N$ step-by-step. At a stage in the factorization, suppose $i$ letters have been removed from each end of $p_N$, and let $r=N-i$. The removed prefix and suffix contain the same terms in reverse order. In particular, then, the number of $1$'s in this removed prefix and suffix are the same. For the prefix, this number is  $|p_i|_1$ and for the suffix it is $|p_N|_1-|p_r|_1$. So \begin{equation}
|p_i|_1 + |p_r|_1 = |p_{i+r}|_1.
\label{pirsum}
\end{equation}
Since $|p_j|_1 = \lfloor (j+1)\alpha\rfloor$, setting $x=\{(i+1)\alpha\}$ and $y=\{(r+1)\alpha\}$ gives $\lfloor x+y-\alpha\rfloor = 0$. Thus at every stage of forming the shortest-border factorization, we have 
\begin{equation}
\alpha \leq x+y < 1+ \alpha.
\label{axy}
\end{equation}
Suppose, for the sake of a contradiction, that a term $u$ has length $q>T$. Our goal is to apply Lemma~\ref{lem5} to $x$ and a suitably chosen $z$ to get a contradiction.  There are two cases to consider: (a) either we are removing a shortest proper border, or (b) we are at the last step and $u$ is unbordered. In case (a), the two occurrences of $u$ start at $i+1$ and $r-q+1$, so choose $z=\{(r-q+1)\alpha\}$. In case (b), the single occurrence of $u$ starts at $i+1$ and is of length $r-i$, so choose $z=x$. In either case, $y=\{z+q\alpha\}$, and the estimate from Lemma~\ref{lem5} gives $x+y<\alpha$ or $x+y>2-\alpha>1+\alpha$. Both contradict \eqref{axy}. Therefore every term has length at most $T$.

Appendix~\ref{app:attainment} provides an explicit construction of a prefix of ${\bf c}_\alpha$
whose shortest-border factorization contains a term of length $T$.

For $\alpha > 1/2$, we can use the fact that ${\bf c}_{1-\alpha}$ is the bitwise complement of ${\bf c}_\alpha$. (See \cite[Lemma 9.1.2]{Allouche&Shallit:2003}.) Thus for these $\alpha$ we get $\max\limits_{N\geq 1} L(N) = \lceil 1/(1-\alpha)\rceil$.
\end{proof}

\section{The Fibonacci word }\label{sec:fibonacci}

In this section we specialize to the Fibonacci word ${\bf f}$, which is a characteristic Sturmian word with slope $\alpha=(3-\sqrt{5})/2$. One of our tools is {\tt Walnut}, a theorem-prover for (generalized) automatic sequences, such as $\bf f$.  For more information, see \cite{Mousavi:2016,Shallit:2023}.

{\tt Walnut} works with the Fibonacci word via the {\it Zeckendorf} or {\it Fibonacci numeration system} \cite{Lekkerkerker:1952,Zeckendorf:1972}, which is based on the Fibonacci numbers $F_n$. In the Zeckendorf numeration system, we represent a natural number $n$ as a binary string $(n)_F := e_t e_{t-1} \cdots e_2$, where $n = \sum_{2 \leq i \leq t} e_i F_i$,  $F_0 = 0$, $F_1 = 1$, and $F_n = F_{n-1} + F_{n-2}$ for $n \geq 2$. Write $[x]_F$ for the value of a digit string. In order to get a unique representation (ignoring leading zeros), we enforce the condition that no two consecutive Fibonacci numbers appear in the summation; that is, we require that $(n)_F$ contain no occurrence of the block $11$.

The Fibonacci word $\bf f$ has many different descriptions, but for us the most important are
\begin{itemize}
    \item $\bf f$ is the fixed point of the morphism 
    sending $0 \rightarrow 01$ and $ 1 \rightarrow 0$.

    \item ${\bf f}[n]$ is the last bit in the Zeckendorf representation of $n$.

    \item ${\bf f}={\bf c}_{2-\varphi}$, where $\varphi=\frac{1+\sqrt{5}}{2}$.
\end{itemize}

From this last definition of ${\bf f}$ as the characteristic Sturmian word
of slope $2-\varphi$ and from Theorem~\ref{thm:sturmian_mbfl}, we see
that $\mbfl({\bf f}[0..n-1])\leq \ceil{\frac{1}{2-\varphi}} = 3$ for all $n\geq 1$.

\begin{theorem}\label{thm:fib-automata}
Let $M(n)=\max_{j\geq n}\mbfl({\bf f}[n..j])$. Then $M(n) < \infty$ for all $n$.  The relations $\mbfl({\bf f}[i..j])=k$ and $M(n)=x$ are recognized by Fibonacci automata with $60$ and $11$ states, respectively. Moreover,
\[
\{n\geq0:M(n)=3\}=\{2\lfloor\varphi k\rfloor+k:k\geq0\},
\]
and $M(n)\leq\lfloor\varphi^2n\rfloor+3$, with equality for infinitely many $n$.
\end{theorem}
The proof is given in Appendix~\ref{app:Fib}.

\begin{theorem}\label{thm:FibFact}
The prefix-width sequence $g(n)=\width({\bf f}[0..n-1])$, with $g(0)=0$, is Fibonacci-regular with a linear representation of dimension $8$.
\end{theorem}
Thus $g(n)=u\mu(e_t)\cdots\mu(e_2)v$ for some fixed vectors $u, v$ and matrices $\mu(0), \mu(1)$. Appendix~\ref{app:FibFact} gives these matrices, the defining recurrences, and the exact sum \eqref{eq:fib-exact-sum} for $S_n=\sum\limits_{i=0}^{F_n-1}g(i)$. In particular, with $C=\sqrt5-\tfrac32$, we get
\[
\frac{S_n}{F_n}\sim\frac C2F_n\approx 0.368\cdot F_n,
\qquad \lim_{N\to\infty}\frac1N\sum_{i=1}^N\frac{g(i)}i=C\approx 0.736.
\]
The first is the ordinary average over $0\leq i<F_n$ and the second is the normalized average from Theorem~\ref{thm:master-asymptotic}.

\section{Statement of AI Usage}
We were assisted by ChatGPT 5.6 Pro, which provided initial versions of the proofs in Sections~\ref{sec:sturm_width}--\ref{sturmian-sec}. All other material was the unassisted work of the authors.  We take full responsibility for the entire contents of the article.

\bibliographystyle{new2}
\bibliography{abbrevs,sbf}

\newpage
\appendix
\numberwithin{theorem}{section}

\section{Proof details for the maximum term length}\label{app:length}

We supply the auxiliary facts and construction used in Theorem~\ref{thm:sturmian_mbfl}. Throughout, $0<\alpha<1/2$, $T=\lceil1/\alpha\rceil$, and $p_\alpha(N)=p_{\alpha,0}(N)$.
By a {\it run\/} we mean a maximal block of occurrences of a single letter.
\begin{lemma}
Every run of $0$'s in ${\bf c}_{\alpha}$ has length $T-2$ or $T-1$.
In particular, $0^T$ is not a factor of ${\bf c}_{\alpha}$.
\label{lem3}
\end{lemma}

\begin{proof}
By telescoping cancellation we have
$$\sum_{1 \leq i \leq n} c_{\alpha} (i) = \lfloor (n+1)\alpha \rfloor - \lfloor \alpha \rfloor = \lfloor (n+1)\alpha \rfloor = |p_{\alpha} (n)|_1.$$
The least $n$ for which
$\lfloor (n+1) \alpha \rfloor = k$ is therefore the position $\ell_k$ of the
$k$'th $1$ in ${\bf c}_{\alpha}$.
Thus $\ell_k = \lceil k/\alpha \rceil - 1$.  
The distance between consecutive $1$'s is therefore
\begin{equation}
\ell_{k+1}-\ell_k = \lceil (k+1)/\alpha \rceil - \lceil k/\alpha \rceil \in \{ T-1, T \},
\label{ell}
\end{equation}
and so there are either $T-2$ or $T-1$ consecutive $0$'s between
consecutive $1$'s.  The initial run of $0$'s is of length $T-2$.
\end{proof}

\begin{lemma}
\label{lem5}
Let $q > T$.  Define $W_q(x)$ to be the word of length $q$ whose $j$'th letter is
$$ \lfloor x + j \alpha \rfloor - \lfloor x+(j-1) \alpha \rfloor.$$
Suppose $k, \ell \geq 1$, and set
$x = \{ k\alpha\}$, $z = \{\ell \alpha\}$, such that  $W_q(x) = W_q(z) = u =
u[1..q]$, where $u$ is an unbordered factor of a Sturmian word of
slope $\alpha$.
Then
\begin{align}
u[1] = 0 & \implies x + \{ z+q\alpha \} < \alpha;  \label{u1}\\
u[1] = 1 & \implies x+ \{ z + q\alpha \} > 2-\alpha . \label{u2}
\end{align}
\end{lemma}
\begin{proof}
Using Lemma~\ref{lem4},
first suppose that $u = 0v1$, with $v$ a palindrome.
Since $q>T$, Lemma~\ref{lem3} says that $v$ contains
a $1$, for otherwise $u$ would contain at least $T$ consecutive $0$'s. Let
$f$ be the number of $0$'s that $u$ starts with, so $0^f 1$ is a prefix
of $u$.  Since $v$ is a palindrome, we know that $1 0^{f-1} 1$ is 
a suffix of $u$; the first $1$ in $1 0^{f-1} 1$ is at position $q-f$.

Since the first $f$ symbols of $u$ are $0$, this means that (in the 
interpretation of rotations mentioned above) no crossing of an integer
boundary occurs with $f$ rotations by $\alpha$, so $x+ f\alpha < 1$
and hence 
\begin{equation}
x<1-f\alpha.
\label{x1}
\end{equation}

Now consider $W_q(z)$, and define $y = \{ z+q\alpha \}$.   
The offset before the $1$ must be in $[1-\alpha,1)$, so if $s \in [0,1)$
is the offset after the $1$ in position $q-f$, we have
$s < \alpha$.  The next
$f$ symbols are $0^{f-1} 1$, so exactly one crossing of an integer boundary
occurs, and hence 
\begin{equation}
y = s+f\alpha -1 < (f+1) \alpha - 1.
\label{x2}
\end{equation}
Adding Eqs.~\eqref{x1} and \eqref{x2} gives $x+y <\alpha$, which proves
\eqref{u1}

The second case is $u = 1v0$.   By performing rotations by
$\alpha$ ``backwards'', we see that if
$W_q(a) = w$ and $b = \{a+q\alpha \}$, then
\begin{equation}
W_q (1-b) = w^R \quad \text{and} \quad \{1-b+q\alpha\} = 1-a.
\label{eq10}
\end{equation}
by the definition of $W$.  

Now $u^R = 0v1$ occurs at offsets $1-\{ z+q\alpha \}$ and $1-\{ x+q\alpha \}$.
By the argument above and \eqref{eq10} we get
$$ (1-\{ z+q\alpha \}) + (1-x) < \alpha,$$
which proves \eqref{u2}.
\end{proof}

\subsection{Lower bound proof}\label{app:attainment}
We show that for any $0< \alpha < 1/2$, there exists a prefix of ${\bf c}_\alpha$ whose shortest-border factorization has a term of length $T=\lceil 1/\alpha\rceil$.

Write $1/\alpha=T-1+\gamma$, where $0<\gamma<1$, and set $A=0^{T-2}1$, $B=0^{T-1}1$. By Lemma~\ref{lem3}, the positions of the $1$'s are $\ell_k=\lceil k/\alpha\rceil-1$, and their gaps satisfy
\[
\ell_{k+1}-\ell_k
=T-1+\lfloor(k+1)\gamma\rfloor-\lfloor k\gamma\rfloor.
\]
Together with the initial block $A$, this shows that ${\bf c}_\alpha=\psi({\bf d}_\gamma)$, where $\psi(0)=A$, $\psi(1)=B$, and ${\bf d}_\gamma=d_1d_2\cdots$ is the lower mechanical word $d_k=\lfloor k\gamma\rfloor-\lfloor(k-1)\gamma\rfloor$.

The word ${\bf d}_\gamma$ has arbitrarily long palindromic prefixes \cite[Thm.~2]{Kimberling:1998}. Choose one, $P=d_1\cdots d_s$, containing a $1$. Its image is a symmetric sequence of unbordered blocks $X_j=\psi(d_j)$, with $X_j=X_{s+1-j}$. Whenever at least two blocks remain, their common outer block is a border. Since $A$ and $B$ are unbordered, the terms in the shortest-border factorization of $\psi(P)$ consist of only $A$'s and $B$'s. Since $P$ contains a $1$ and $\psi(1)=B$, one term in the factorization is $B$, which is of length $T$. This proves the lower bound.

\section{Verification of the Fibonacci automata}
\label{app:Fib}
We give a \texttt{Walnut} verification of Theorem~\ref{thm:fib-automata} and the prefix automaton mentioned in Section~\ref{sec:fibonacci}. We use the notation of that section.

\subsection{The factor automaton}

\begin{proof}[Proof of Theorem~\ref{thm:fib-automata}]
We ``guess'' such an automaton {\tt fwb} accepting those triples $(i,j,k)$ such that $\mbfl({\bf f}[i..j]) = k$
from empirical data, and then verify it,
as discussed in \cite{Shallit:2023}.
Alternatively, we could have used Angluin's learning algorithm, as discussed in \cite{Khodier&Schaeffer&Shallit:2025}, to construct the automaton.

To verify it, we first have to check that {\tt fwb} really does
compute a function of $i$ and $j$.
That is, for every pair $i, j$ with $0 \leq i\leq j+1$, 
there must be one and only $k$ such that ${\tt fwb}(i,j,k)$ evaluates
to {\tt TRUE}.   We can carry this out with the following {\tt Walnut} commands:
\begin{verbatim}
eval fwbtest1 "?msd_fib Ai,j (i<=j+1) => En $fwb(i,j,n)":
eval fwbtest2 "?msd_fib ~Ei,j,k,l $fwb(i,j,k) & $fwb(i,j,l) & k!=l":
\end{verbatim}

The next step is to check that if $i\leq j$ and
${\bf f}[i..j]$ is unbordered, then $\mbfl({\bf f}[i..j]) = j-i+1$.  This is
the ``base case'' of the induction.  For the induction step, we check that
if the shortest border of
${\bf f}[i..j]$ is of length $n>0$, then
$\mbfl({\bf f}[i..j]) = \max(\mbfl({\bf f}[i+n..j-n]), n)$.  We do that with the following {\tt Walnut} code:
\begin{verbatim}
def fibborder "?msd_fib n>=1 & n+i<j+1 & At (t<n) => F[i+t]=F[(j+t+1)-n]"::
# n is the length of a border of F[i..j]

def fibunbordered "?msd_fib ~En $fibborder(i,j,n)"::
def fibbordered "?msd_fib En $fibborder(i,j,n)"::

def fibsbord "?msd_fib ($fibunbordered(i,j) & z=0) | 
($fibbordered(i,j) & $fibborder(i,j,z) &
At $fibborder(i,j,t) => t>=z)"::
# n is the length of the shortest border, or 0 if there is none
def max "?msd_fib c>=a & c>=b & (c=a|c=b)":
eval check_gab1 "?msd_fib Ai,j (i<=j & $fibunbordered(i,j)) => 
   $fwb(i,j,j-i+1)":
eval check_gab2 "?msd_fib Ai (i>=1) => $fwb(i,i-1,0)":
eval check_gab3 "?msd_fib Ai,j,n (i<=j+1 & $fwb(i,j,n)) <=>  
   (i<=j+1 & At,m ($fibsbord(i,j,t) & $fwb(i+t,j-t,m)) => $max(t,m,n))":
\end{verbatim}

Next, we can use {\tt Walnut} to create an automaton that
computes $\mbfl({\bf f}[0..n-1])$ for $n$ given in Zeckendorf
representation.   We use the following {\tt Walnut} code:
\begin{verbatim}
def fwb1 "?msd_fib $fwb(0,n-1,1)":
def fwb2 "?msd_fib $fwb(0,n-1,2)":
def fwb3 "?msd_fib $fwb(0,n-1,3)":
combine FWB fwb1=1 fwb2=2 fwb3=3:
\end{verbatim}
which (after deleting a dead state and renumbering) gives us the DFAO in Figure~\ref{fig1}.  The notation $s/t$ in a circle means that this state is numbered $s$ and has output $t$.
\begin{figure}[H]
\begin{center}
\includegraphics[width=6.5in]{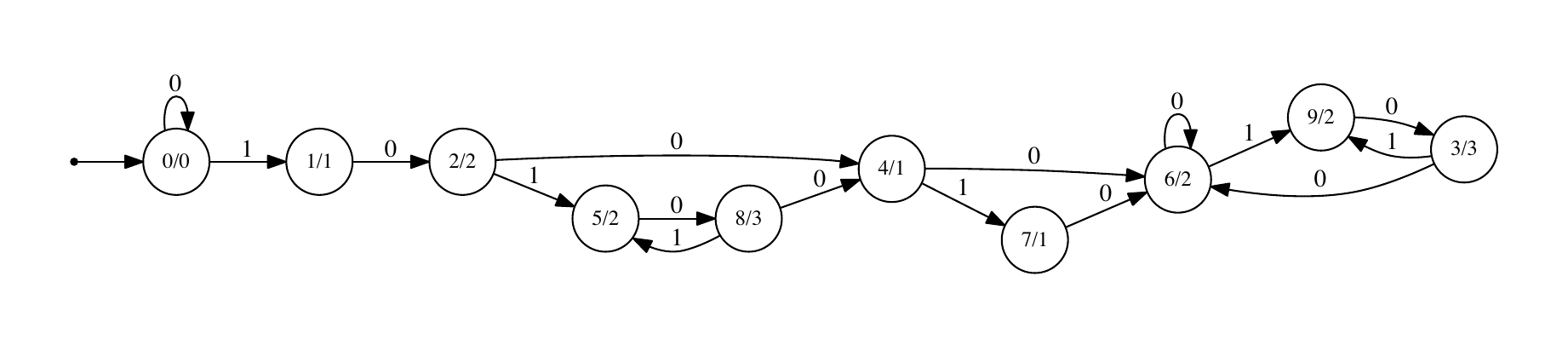}
\caption{Fibonacci automaton for $\mbfl({\bf f}[0..n-1])$.}
\label{fig1}
\end{center}
\end{figure}

To compute $M(n)$,
we can use the following {\tt Walnut} code:
\begin{verbatim}
def maxshift "?msd_fib (An,m $fwb(i,n,m) => m<=z) & Et $fwb(i,t,z)":
eval M_exists "?msd_fib An Ex $maxshift(n,x)":
\end{verbatim}
which also verifies that $M(n) < \infty$ for all $n$.

From this we can deduce those $n$ for which $M(n)=3$; they are the $n$ accepted by
the automaton in Figure~\ref{fig2}.
\begin{verbatim}
def three "?msd_fib $maxshift(n,3)":
\end{verbatim}
\begin{figure}[H]
\begin{center}
\includegraphics[width=5.5in]{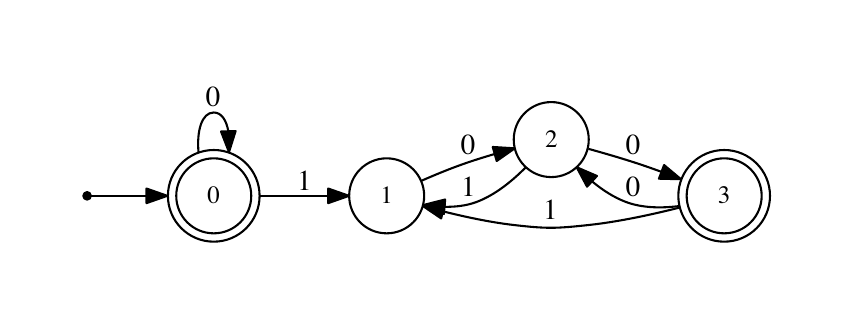}
\caption{Automaton accepting those $n$ for which $\mbfl({\bf f}[n..j]) \leq 3$ for all $j\geq n$.}
\label{fig2}
\end{center}
\end{figure}
The first few $n$ are
$0,3,8,11,16,21,24,29,32,37,42,\ldots$.   This is the
sequence $2\lfloor \varphi n \rfloor + n$.

To check this, we can use the following {\tt Walnut} code.  Here we are using the code for computing $\lfloor \varphi^2 n \rfloor$ from \cite[p.~278]{Shallit:2023}.
\begin{verbatim}
eval thm "?msd_fib Ai,m,n $maxshift(i,n) & $phi2n(i,m) => n<=m+3"::
eval tmp2 "?msd_fib Ai Ej,m,n j>i & $maxshift(j,n) & $phi2n(j,m) & n=m+3":   
\end{verbatim}
\end{proof}

\section{Exact width of Fibonacci prefixes}\label{app:FibFact}
\begin{proof}[Proof of Lemma~\ref{lem:xyx}]
The proof is by induction on $|x|$. The case $x=\epsilon$ is immediate. Suppose $|x|>0$. If $x$ is unbordered, then $x$ is the shortest border of $xyx$ and the identity follows from the definition of a shortest-border factorization. Otherwise, let $u$ be the shortest border of $x$ and write $x=uvu$. Then $u$ is unbordered and is also the shortest border of $xyx$.
By the induction hypothesis, we have
\begin{align*}
\sbfw(xyx)&=2+\sbfw(vuyuv)\\
&=2+2\sbfw(v)+\sbfw(uyu)
\\
&=2(2+\sbfw(v))+\sbfw(y)\\
&=2\sbfw(x)+\sbfw(y).
\end{align*}
\end{proof}
\subsection{Proof of the recurrence identities}
The following identities underlie Theorem~\ref{thm:FibFact}. For every binary string $x$ without $11$,
\begin{align}
g([1010x]_F)&=-g([100x]_F)+2g([1000x]_F),\label{eq1}\\
g([10000x]_F)&=-2g([x]_F)+g([10x]_F)+2g([100x]_F),\label{eq2}\\
g([10010x]_F)&=-g([x]_F)+2g([1000x]_F),\label{eq3}\\
g([100010x]_F)&=-2g([10x]_F)-2g([100x]_F)+5g([1000x]_F).\label{eq4}
\end{align}

The proof uses Lemma~\ref{lem:xyx}. A centered dot denotes concatenation, and $u^{-1}v$ denotes the suffix left after deleting the prefix $u$ from $v$.
\begin{proof} The case $x=\epsilon$ is checked directly. Let $m=|x|\geq 1$. We use $F_i$ to denote the $i$'th Fibonacci number. Let $f_i$ denote the $i$'th Fibonacci word; i.e., $f_i$ is the prefix of ${\bf f}$ of length $F_i$.  The words $f_i$ satisfy the following recurrence:
$f_i=f_{i-1}f_{f-2}$ for $i\geq 3$.  Applying the recurrence again gives $f_{i}=f_{i-2}f_{i-3}f_{i-2}$ for $i\geq 4$, which we shall use frequently. Also note that $F_{m+2} > [x]_F$. 

Let $w_1=\f[0..[1010x]_F-1]$, $w_2=\f[0..[10000x]_F-1]$, $w_3=\f[0..[10010x]_F-1]$, $w_4=\f[0..[100010x]_F-1]$, $u=\f[0..[1000x]_F-1]$, $v=\f[0..[100x]_F-1]$, $s=\f[0..[10x]_F-1]$,  and $t=\f[0..[x]_F-1]$. Since $F_{m+2}>[x]_F$, we know that $t$ is a prefix of $f_{m+2}$. We can write $w_1=f_{m+5}f_{m+3}t$, $w_2 = f_{m+6}t$, $w_3=f_{m+6}f_{m+3}t$, $w_4=f_{m+7}f_{m+3}t$, $u=f_{m+5}t$, $v=f_{m+4}t$, and $s=f_{m+3}t$. 

\bigskip

\noindent (\ref{eq1}): First we assume that $[x]_F\leq F_{m+1}$. Then $t$ is a prefix of $f_{m+1}$. For $v$ we have
\begin{align*}
    v &= f_{m+4}t \\
    &= f_{m+2}f_{m+1}f_{m+2}t \\
     &=  t(t^{-1}f_{m+2})t(t^{-1}f_{m+1})t(t^{-1}f_{m+2})t. 
\end{align*}
Repeatedly applying Lemma~\ref{lem:xyx} gives \[g([100x]_F) = 4g([x]_F) + 2\sbfw(t^{-1}f_{m+2}) + \sbfw(t^{-1}f_{m+1}).\]
For $u$ we have
\begin{align*}
    u &= f_{m+5}t \\
    &= f_{m+3}f_{m+2}f_{m+3}t \\
    &= f_{m+1}f_mf_{m+1}f_{m+2}f_{m+1}f_mf_{m+1}t \\
    &= t(t^{-1}f_{m+1})(f_mt)(t^{-1}f_{m+1})t(t^{-1}f_{m+2})t(t^{-1}f_{m+1})(f_mt)(t^{-1}f_{m+1})t
\end{align*}
Lemma~\ref{lem:xyx} similarly gives \[g([1000x]_F) = 4g([x]_F) + 4\sbfw(t^{-1}f_{m+1}) + 2\sbfw(f_{m}t)+\sbfw(t^{-1}f_{m+2}).\]
Finally, for $w_1$ we have 

\resizebox{\linewidth}{!}{
  \begin{minipage}{\linewidth}
 \begin{align*}
    w_1 &=  f_{m+5}f_{m+3}t \\
    &= f_{m+3}f_{m+2}f_{m+3}f_{m+3}t \\
    &= f_{m+1}f_mf_{m+1}f_{m+1}f_mf_{m+1}f_mf_{m+1}f_{m+1}f_mf_{m+1}t\\
    &= t(t^{-1}f_{m+1})(f_mt)(t^{-1}f_{m+1})t(t^{-1}f_{m+1})(f_mt)(t^{-1}f_{m+1})(f_mt)(t^{-1}f_{m+1})t(t^{-1}f_{m+1})(f_mt)(t^{-1}f_{m+1})t
\end{align*}
  \end{minipage}}\vspace{0.5cm}

\noindent Lemma~\ref{lem:xyx} gives \[g([1010x]_F) = 4g([x]_F) + 7\sbfw(t^{-1}f_{m+1})+ 4\sbfw(f_{m}t).\]
Substituting the above identities into $2g([1000x]_F)-g([100x]_F)$, we see that $g([1010x]_F) = 2g([1000x]_F)-g([100x]_F)$.

Suppose $[x]_F > F_{m+1}$. Write $t = f_{m+1}p$ where $p$ is a nonempty prefix of $f_m$. For $v$ we have
\begin{align*}
    v &= f_{m+4}f_{m+1}p \\
      &= f_{m+2}f_{m+1}f_{m+2}f_{m+1}p \\ 
      &= f_{m+1}f_mf_{m+1}f_{m+1}f_mf_{m+1}p \\
      &=  (f_{m+1}p)(p^{-1}f_m)p(p^{-1}f_{m+1})p(p^{-1}f_{m+1})p(p^{-1}f_m)(f_{m+1}p). 
\end{align*}
Lemma~\ref{lem:xyx} gives \[g([100x]_F) = 3\sbfw(p) + 2\sbfw(p^{-1}f_{m+1}) + 2\sbfw(p^{-1}f_{m})+2\sbfw(f_{m+1}p).\]
For $u$ we have
\begin{align*}
    u &= f_{m+5}f_{m+1}p \\
    &= f_{m+3}f_{m+2}f_{m+3}f_{m+1}p \\
    &= f_{m+1}f_mf_{m+1}f_{m+1}f_mf_{m+1}f_mf_{m+1}f_{m+1}p  \\
    &= p(p^{-1}f_{m+1})p(p^{-1}f_mf_{m+1})(f_{m+1}p)(p^{-1}f_m)(f_{m+1}p)(p^{-1}f_mf_{m+1})p(p^{-1}f_{m+1})p.
\end{align*}
Lemma~\ref{lem:xyx} gives \[g([1000x]_F) = 4\sbfw(p) + 2\sbfw(p^{-1}f_{m+1}) + 2\sbfw(p^{-1}f_{m}f_{m+1})+2\sbfw(f_{m+1}p) + \sbfw(p^{-1}f_m).\]
Finally, for $w_1$ we have 

\resizebox{\linewidth}{!}{
  \begin{minipage}{\linewidth}
\begin{align*}
    w_1 &=  f_{m+5}f_{m+3}f_{m+1}p \\
    &= f_{m+5}f_{m+1}f_mf_{m+1}f_{m+1}p \\
    &= f_{m+3}f_{m+2}f_{m+3}f_{m+1}f_mf_{m+1}f_{m+1}p\\
    &= f_{m+1}f_mf_{m+1}f_{m+1}f_mf_{m+1}f_mf_{m+1}f_{m+1}f_mf_{m+1}f_{m+1}p\\
    &= p(p^{-1}f_{m+1})p(p^{-1}f_mf_{m+1})(f_{m+1}p)(p^{-1}f_mf_{m+1})p(p^{-1}f_mf_{m+1})(f_{m+1}p)(p^{-1}f_mf_{m+1})p(p^{-1}f_{m+1})p.
\end{align*}\end{minipage}}\vspace{0.5cm}

\noindent   Lemma~\ref{lem:xyx} gives \[g([1010x]_F) = 5\sbfw(p) + 4\sbfw(p^{-1}f_{m}f_{m+1})+ 2\sbfw(p^{-1}f_{m+1})+ 2\sbfw(f_{m+1}p).\]
Substituting the above identities into $2g([1000x]_F)-g([100x]_F)$, we get $g([1010x]_F) = 2g([1000x]_F)-g([100x]_F)$.
\bigskip

\noindent (\ref{eq2}): 
Since $t$ is a prefix of $f_{m+2}$, it is also a prefix of $v$ and $s$. Thus $v=f_{m+4}t=t(t^{-1}f_{m+4})t=tr_1t$ and $s=f_{m+3}t = t(t^{-1}f_{m+3})t=tr_2t$ where $r_1$, $r_2$ are words. For $w_2$ we have
\begin{align*}
    w_2 &= f_{m+6}t\\
        &= f_{m+4}f_{m+3}f_{m+4}t \\
        &= t(t^{-1}f_{m+4})t(t^{-1}f_{m+3})t(t^{-1}f_{m+4})t \\
        &= tr_1tr_2tr_1t,
\end{align*}
By repeatedly applying Lemma~\ref{lem:xyx}, we get 
\begin{align*}
    \sbfw(tr_1t\ r_2\ tr_1t)&= 4\sbfw(t) + 2\sbfw(r_1) + \sbfw(r_2) \\
 &= 2\sbfw(tr_1t) + \sbfw(tr_2t) - 2\sbfw(t),
 \end{align*}
which means $g([10000x]_F) = 2g([100x]_F) + g([10x]_F) - 2g([x]_F)$.

\bigskip

\noindent (\ref{eq3}): Since $t$ is a prefix of $f_{m+2}$, it is also a prefix of $u$, and so $u=f_{m+5}t=t(t^{-1}f_{m+5})t=tr_3t$ where $r_3$ is a word. For $w_3$ we have
\begin{align*}
    w_3 &= f_{m+6}f_{m+3}t\\
        &= f_{m+5}f_{m+4}f_{m+3}t \\
        &= f_{m+5}f_{m+5}t \\
        &= t(t^{-1}f_{m+5})t(t^{-1}f_{m+5})t \\
        &= tr_3tr_3t.
\end{align*} 
By repeatedly applying Lemma~\ref{lem:xyx}, we get
\[  \sbfw(tr_3tr_3t) =3\sbfw(t)+2\sbfw(r_3) = 2\sbfw(tr_3t) - \sbfw(t),\] 
which means $g([10010x]_F)=2g([1000x]_F) - g([x]_F)$.    

\bigskip
\noindent (\ref{eq4}): Let $r=t^{-1}f_{m+2}$ and $d=rf_{m+3}$. Since $tr=f_{m+2}$, we have
\[ sd=f_{m+3}trf_{m+3}=f_{m+5},\qquad w_1=sds. \]
For $w_4$ we have
\begin{align*}
w_4 &= f_{m+5}f_{m+4}f_{m+5}s\\
    &= f_{m+5}f_{m+5}f_{m+2}f_{m+3}s\\
    &= sd(f_{m+5}t)(rf_{m+3})s=sduds.
\end{align*}
Lemma~\ref{lem:xyx} gives
\[
\sbfw(w_1)=2\sbfw(s)+\sbfw(d),\qquad
\sbfw(w_4)=2\sbfw(s)+2\sbfw(d)+\sbfw(u).
\]
By substituting  $\sbfw(d) = \sbfw(w_1)-2\sbfw(s)$ into $\sbfw(w_4)$, we get
\begin{align*}
\sbfw(w_4)&=2\sbfw(w_1)+\sbfw(u)-2\sbfw(s)\\
          &=5\sbfw(u)-2\sbfw(v)-2\sbfw(s),
\end{align*}
which is exactly~\eqref{eq4}.
\end{proof}

\subsection{The linear representation}
\begin{corollary}\label{cor:linear-representation}
    We have the following linear representation
$(u, \mu, v)$ for $g(n)$:
\begin{align*}
u &= \left[\begin{array}{cccccccc}
1&0&0&0&0&0&0&0
\end{array} \right] \\[.1in]
\mu(0) &= \left[\begin{array}{cccccccc}
  1& 0& 0& 0& 0& 0& 0& 0\\
  0& 0& 1& 0& 0& 0& 0& 0\\
  0& 0& 0& 1& 0& 0& 0& 0\\
  0& 0& 0& 0& 0& 1& 0& 0\\
  0& 0& 0&-1& 0& 2& 0& 0\\
 -2& 0& 1& 2& 0& 0& 0& 0\\
 -1& 0& 0& 0& 0& 2& 0& 0\\
  0& 0&-2&-2& 0& 5& 0& 0
  \end{array} \right] \ \quad \
\mu(1) = \left[\begin{array}{cccccccc}
 0&1&0&0&0&0&0&0\\
 0&0&0&0&0&0&0&0\\
 0&0&0&0&1&0&0&0\\
 0&0&0&0&0&0&1&0\\
 0&0&0&0&0&0&0&0\\
 0&0&0&0&0&0&0&1\\
 0&0&0&0&0&0&0&0\\
 0&0&0&0&0&0&0&0\\
   \end{array} \right] \\[.1in]
   v^T &= 
   \left[\begin{array}{cccccccc}
 0&1&1&3&3&3&6&7
 \end{array}\right]
 \end{align*}
 \end{corollary}

 \begin{proof}
 Following \cite[\S 2.3]{Berstel&Reutenauer:2011}, it suffices to find a prefix-closed system of relations for $g'(w)$, where $g'(w) = g([w]_F)$ if $w$ has no $11$, and is $0$ otherwise.  From the relations above, the set
 $$ \{ g'(x), g'(1x), g'(10x), g'(100x), g'(101x), g'(1000x), g'(1001x), g'(10001x) \}$$
 suffices.  Define 
 $$V(x) = \left[ 
 \begin{array}{c}
 g'(x) \\
 g'(1x) \\
 g'(10x) \\
 g'(100x) \\
 g'(101x) \\
 g'(1000x) \\
 g'(1001x) \\
 g'(10001x) 
 \end{array}
 \right].$$
It is then easy to check, using Eqs.~\eqref{eq1}--\eqref{eq4} that
 $\mu(a) V(x) = V(ax)$ for $a \in \{0,1\}$, and
 $V(\epsilon) = v$.
 \end{proof}

\subsection{Derivation of the exact sums}\label{app:fib-sums}
For $S_n=\sum\limits_{i=0}^{F_n-1}g(i)$, the exact formula is
\begin{equation}\label{eq:fib-exact-sum}
\begin{split}
S_n={}&-\frac{(-1)^n}{5}-\frac{3F_n}{4}+\frac{F_{n+1}}4
+\frac{19F_{2n}}{20}-\frac{3F_{2n+2}}{10}\\
&+\frac{F_{-n}}2+\frac{F_{-(n+1)}}4\qquad(n\geq2),
\end{split}
\end{equation}
where $F_{-k}=(-1)^{k+1}F_k$.

For $n\geq2$, legal Zeckendorf strings of length $n-2$ represent precisely the integers $0\leq i<F_n$. Since the linear representation vanishes on strings containing $11$,
\[
S_n=u(\mu(0)+\mu(1))^{n-2}v.
\]
The minimal polynomial of $\mu(0)+\mu(1)$ is
\[
(X+1)(X^2-3X+1)(X^2+X-1)(X^2-X-1).
\]
It gives an order-seven recurrence for $S_n$. The expression in \eqref{eq:fib-exact-sum} satisfies this recurrence and the initial values $S_2,\ldots,S_8=0,1,2,8,20,59,153$, establishing the formula. Using $F_n\sim\varphi^n/\sqrt5$ in its leading terms yields
\[
S_n\sim\tfrac12(\sqrt5-\tfrac32)F_n^2.
\]
Dividing by $F_n$ gives the ordinary average over $0\leq i<F_n$ stated in Section~\ref{sec:fibonacci}.

\end{document}